\PassOptionsToPackage{reqno}{amsmath}
\documentclass[11pt,a4paper,reqno]{amsart}
\usepackage[margin=2.5cm]{geometry}
\usepackage[T1]{fontenc}
\usepackage{amsmath,amssymb,mathtools}
\usepackage{enumitem}
\setlist[enumerate,1]{label=\arabic*.,ref=\arabic*}
\setlist[enumerate,2]{label=\alph*.,ref=\alph*}
\setlist[enumerate,3]{label=\roman*.,ref=\roman*}
\setlist[enumerate,4]{label=\Alph*.,ref=\Alph*}

\usepackage{xcolor}
\definecolor{linkblue}{RGB}{0,70,140}

\usepackage[hidelinks,pagebackref]{hyperref}
\hypersetup{
    colorlinks=true,
    allcolors=linkblue,
    bookmarksnumbered=true
}

\makeatletter

\def\section{\@startsection{section}{1}%
  \z@{1.5\baselineskip}%
  {.7\baselineskip}%
  {\normalfont\large\bfseries\centering}}

\def\subsection{\@startsection{subsection}{2}%
  \z@{1.1\baselineskip}%
  {.5\baselineskip}%
  {\normalfont\normalsize\bfseries}}

\def\subsubsection{\@startsection{subsubsection}{3}%
  \z@{.8\baselineskip}%
  {.3\baselineskip}%
  {\normalfont\normalsize\bfseries}}

\makeatother

\newtheorem{theorem}{Theorem}[section]
\newtheorem{lemma}[theorem]{Lemma}
\newtheorem{proposition}[theorem]{Proposition}
\newtheorem{corollary}[theorem]{Corollary}
\theoremstyle{definition}

\theoremstyle{remark}
\newtheorem{remark}[theorem]{Remark}

\newtheorem*{restatedsplitting}{Lemma~\ref{lem:splitting}}
\newtheorem*{restatedflagexistence}{Lemma~\ref{lem:flag-existence}}

\newcommand{\Q}{\mathbb{Q}}
\newcommand{\Z}{\mathbb{Z}}
\newcommand{\C}{\mathbb{C}}

\newcommand{\rk}{\operatorname{rk}}
\newcommand{\defect}{\operatorname{def}}
\newcommand{\s}{\mathfrak{s}}

\newcommand{\cost}{\operatorname{cost}}
\newcommand{\disj}{\sqcup}

\DeclareMathOperator{\codim}{codim}

\title{Dual defects of lattice configurations: non-splitting flags and optimal Cayley decompositions}

\author{Fedor Selyanin}

\thanks{
\textit{International Laboratory of Cluster Geometry},
National Research University ``Higher School of Economics'', Moscow\\
\textit{Email}: \href{mailto:fselyanin@hse.ru}{fselyanin@hse.ru}
}

\begin{document}

\begin{abstract}
A finite lattice configuration $A\subset\Z^d$ is called
dual defective if its $A$-discriminant is trivial,
or equivalently, if the dual variety of the associated
projective toric variety $X_A$ is not a hypersurface.
Several combinatorial descriptions of dual defectivity
are known. Although necessarily equivalent, their
direct combinatorial equivalence is far from evident.
To complete the combinatorial comparison initiated
by Cattani and Dickenstein, it remains to derive
the Furukawa--Ito description in terms of Cayley
decompositions from the Curran--Cattani description
in terms of non-splitting flags.
We prove this implication by establishing a min--max identity for the Gale dual configuration.
We also give a necessary and sufficient condition for a Cayley decomposition to be optimal, i.e., to attain the dual defect in the Furukawa--Ito formula.
\end{abstract}

\maketitle
\pagestyle{plain}

\tableofcontents

\section{Introduction}
\label{sec:introduction}

Let $A=(a_1,\ldots,a_n)$ be a finite indexed configuration
of points in $\Z^d$ which affinely generates $\Z^d$ over
$\Z$.
For $x=(x_1,\ldots,x_d)\in(\C\setminus 0)^d$
and $u=(u_1,\ldots,u_d)\in\Z^d$, we use the
multi-index notation
\[
x^u=x_1^{u_1}\cdots x_d^{u_d}.
\]

The associated \textbf{projective toric variety}
$X_A\subset\mathbb P^{n-1}$ is the Zariski closure
of the image of the monomial map
\[
(\C\setminus 0)^d\longrightarrow\mathbb P^{n-1},
\qquad
x\longmapsto(x^{a_1}:\cdots:x^{a_n}).
\]
We refer to \cite[Chapter~5]{GKZ1994} for the
basic theory of toric varieties in this setting.

Recall that the \textbf{projective dual variety}
$X^\vee$ of a projective variety
$X\subset\mathbb P^{n-1}$ is the Zariski closure,
in the dual projective space, of the set of
hyperplanes tangent to $X$ at its smooth points.

In the toric setting, the projective dual variety
admits an equivalent description in terms of
the theory of $A$-discriminants of Gelfand,
Kapranov and Zelevinsky
\cite[Chapter~9]{GKZ1994}.
Namely, $X_A^\vee$ is the Zariski closure of the locus of
points $(c_1:\cdots:c_n)\in(\mathbb P^{n-1})^\vee$,
representing the hyperplanes $\sum_{i=1}^n c_i z_i=0$,
for which the Laurent polynomial
\[
f(x)=\sum_{i=1}^n c_i x^{a_i}
\]
has a singular zero in the algebraic torus
$(\C\setminus 0)^d$.
If $X_A^\vee$ is a hypersurface, its irreducible
defining polynomial is called the
\textbf{$A$-discriminant}. Otherwise, the $A$-discriminant is defined to be $1$.

The variety $X_A$ is called \textbf{dual defective}
if its dual variety is not a hypersurface.
More generally, the \textbf{dual defect} is defined as
\[
\defect(X_A)=\codim X_A^\vee-1.
\]

We also call the configuration $A$ defective
if $X_A$ is dual defective.

There are four known combinatorial criteria
for defectivity of lattice configurations,
formulated in terms of:
\begin{enumerate}
\item $\underline{\boldsymbol{\sigma}}$-matrices
(Dickenstein, Feichtner and Sturmfels
\cite[Corollary~4.5]{DickensteinFeichtnerSturmfels2007}),
\item iterated circuits
(Esterov \cite[Conjecture~2.20]{Esterov2010},
\cite[Theorem~1.6]{Esterov2018}),
\item non-splitting flags
(Curran and Cattani \cite[Theorem~18]{CurranCattani2007}),
\item Cayley decompositions
(Furukawa and Ito \cite[Theorem~1.3 and Corollary~1.5]{FurukawaIto2021}).
\end{enumerate}

These four criteria are discussed and compared
in detail by Cattani and Dickenstein
\cite{CattaniDickenstein2022}.
Although necessarily equivalent, their direct
combinatorial equivalence is far from evident.
Cattani and Dickenstein established the direct
combinatorial equivalence of the first three
criteria and showed that the Furukawa--Ito
description of defectivity implies the other three.
The converse implication was left open
\cite[Remark~3]{CattaniDickenstein2022}.

The first three criteria are closely related:
each characterizes non-defectivity by the existence
of a certain combinatorial structure of maximal
possible rank, dimension or length.
The Furukawa--Ito criterion is of a different nature,
providing a structural classification of defective
configurations themselves.

We briefly recall the two criteria that will be
used in this paper.

\subsection*{Two descriptions of dual defectivity}

Let $A=(a_1,\ldots,a_n)$ be a configuration of $n$
lattice points affinely generating $\Z^d$.
Its Gale dual $B=(b_1,\ldots,b_n)$ is a
configuration of $n$ vectors generating $\Z^m$,
where $m=n-d-1$, with each vector $b_i$
corresponding to the point $a_i$.
The configuration $B$ determines $A$ up to affine
equivalence (see Section~\ref{subsec:gale}
for the construction and its properties). The Gale dual $B$ satisfies
\[
\sum_{b\in B}b=0.
\]

For a lattice vector configuration $C$, let $L(C)$
be its rational linear span and $\rk C=\dim L(C)$.

We assume that $A$ is not a pyramid, i.e., that each point lies in the affine span of the others. Equivalently, $B$ contains no zero vectors. The pyramidal case reduces to the non-pyramidal one, as explained in Remark~\ref{rem:pyramids}.

\medskip
\noindent\textbf{Non-splitting flags.}

A subconfiguration $F$ of $B$ is called a
\textbf{flat} if it contains all the vectors of $B$
belonging to its linear span $L(F)$.
A flag of flats
\[
\varnothing=F_0\subsetneq F_1\subsetneq
\cdots\subsetneq F_k,
\qquad \rk F_j=j,
\]
is called \textbf{non-splitting} if
\[
\sum_{b\in F_j}b\notin L(F_{j-1})
\qquad\text{for }j=1,\ldots,k.
\]

Since the sum of all the vectors in $B$ is zero,
the length of a non-splitting flag cannot exceed
$m-1$.
The criterion of Curran and Cattani
\cite[Theorem~18]{CurranCattani2007} states that $A$ is
non-defective if and only if $B$ admits a
non-splitting flag of length $m-1$.

More generally, for a nonempty vector configuration $C$
without zero vectors, let $\lambda(C)$ denote the maximal
length of a non-splitting flag in $C$.
If the vectors of $C$ sum to zero, we call $C$
\textbf{$\lambda$-non-defective} if
$\lambda(C)=\rk C-1$, and \textbf{$\lambda$-defective} if
$\lambda(C)<\rk C-1$.
This terminology distinguishes the flag criterion from the
criterion in terms of partitions used below.

\medskip
\noindent\textbf{The Furukawa--Ito classification.}
A \textbf{Cayley decomposition}
\[
A=A_1*\cdots*A_p
\]
is a partition of $A$ induced by an affine
lattice projection of $A$ onto the vertices
of a standard $(p-1)$-dimensional simplex.
The blocks $A_i$ are the preimages of its vertices. 

Such a decomposition is said to be
\textbf{of join type} if the direction spaces
\[
L(A_1-A_1),\ldots,L(A_p-A_p)
\]
of the affine spans of its blocks are in direct sum,
or, equivalently, if
\[
\dim A=p-1+\sum_{i=1}^p\dim A_i.
\]
In other words, the Cayley decomposition is of
join type if the dimension of $A$ is maximal
among Cayley configurations with the given
dimensions of the blocks.

For an affine lattice projection $\pi$, let $\pi_{\rm lin}$ denote
its linear part extended to $\Q$, and write $\ker\pi=\ker\pi_{\rm lin}$.
Furukawa and Ito \cite[Theorem~1.3 and Corollary~1.5]{FurukawaIto2021}
showed that $A$ is defective if and only if it
admits a Cayley decomposition into $p$ blocks
and an affine lattice projection $\pi$ such that
the induced decomposition
\[
\pi(A)=\pi(A_1)*\cdots*\pi(A_p)
\]
is of join type and
\[
\dim\ker\pi<p-1.
\]

\subsection*{Main results}
All four criteria admit quantitative versions,
which allow one to compute the dual defect itself.
In particular, the Cattani--Dickenstein formula
\cite[Theorem~3.8]{CattaniDickenstein2022} gives
\begin{equation}\label{eq:defect-flags}
\defect(X_A)=m-1-\lambda(B).
\end{equation}

The Furukawa--Ito formula \cite[Corollary~1.5]{FurukawaIto2021} gives
\begin{equation}\label{eq:defect-cayley}
\defect(X_A)=\max(p-1-c),
\end{equation}
where the maximum is taken over all Cayley decompositions
and all affine lattice projections $\pi$ preserving the
Cayley structure and making the induced decomposition of
join type. Both the number $p$ of blocks and the kernel dimension
$c=\dim\ker\pi$ vary in the maximum. 

The Furukawa--Ito formula admits a Gale dual
reformulation in terms of partitions of $B$
(see Corollary~\ref{cor:projection-cost}
and the outline of the proofs below).

We call a Cayley decomposition \textbf{optimal}
if, together with a suitable projection, it attains
this maximum. An optimal Cayley decomposition is called
\textbf{minimal optimal} if no two or more of its
blocks can be merged while preserving optimality.

Furukawa and Ito
\cite[Theorem~5.1(4) and Remark~5.2]{FurukawaIto2021}
proved that the minimal optimal Cayley decomposition
is unique up to reordering of the blocks and can be
obtained from any optimal Cayley decomposition by
merging some of its blocks.

The present paper has two main results.

\medskip
\noindent\textbf{1. Combinatorial equivalence of the
defect formulas (Min--max theorem).}
We give a combinatorial proof of the equivalence
of the two formulas for the dual defect, one in terms
of non-splitting flags and the other in terms of
Cayley decompositions (Theorem \ref{thm:min-max}).

We refer to this result as a min--max theorem since
it equates the minimum over non-splitting flags
in the Cattani--Dickenstein formula with the maximum
over Cayley decompositions and projections
in the Furukawa--Ito formula.
One direction of the inequality is relatively easy
to establish:
\[
m-1-k\geq p-1-\dim\ker\pi
\]
for every non-splitting flag of length $k$ and
every Cayley decomposition and projection as above
(see \cite[Proposition~4.15]{CattaniDickenstein2022}
and Proposition~\ref{prop:lambda-le-nu}).

The min--max theorem (Theorem~\ref{thm:min-max})
answers the question raised by Cattani and
Dickenstein in \cite[Remark~3]{CattaniDickenstein2022}
and thus completes the direct combinatorial
comparison of the four criteria for dual defectivity.

\medskip
\noindent\textbf{2. A criterion for optimality of
Cayley decompositions.}
We establish a necessary and sufficient criterion
for a Cayley decomposition to be optimal
(Corollary~\ref{cor:cayley-optimality}).
The criterion itself is new, even from the
algebro-geometric point of view.

In the Gale dual setting, this criterion takes
a particularly simple form
(Theorem~\ref{thm:optimality}):
the necessary conditions obtained by Cattani and
Dickenstein
\cite[Corollaries~4.12--4.13]{CattaniDickenstein2022}
are also sufficient.
This confirms the expectation expressed in
\cite[Remark~4]{CattaniDickenstein2022}, provided that the
condition on the individual blocks from Corollary~4.12
is included.

Moreover, we show that the blocks of a minimal optimal
Cayley decomposition can be recovered from the spans
of the last flats of longest non-splitting flags
(Proposition~\ref{prop:reconstruction}).
In particular, this gives a combinatorial proof
of the uniqueness of the minimal optimal decomposition.

\subsection*{Outline of the proofs}

Throughout the proofs, we work in the Gale dual
setting, in which the Furukawa--Ito formula admits
a particularly simple reformulation
(see Section~\ref{subsubsec:gale-cayley} and
\cite[Section~4.1]{CattaniDickenstein2022}). Let us recall this reformulation.

For a vector configuration $B$, we write
\[
\s(B)=\sum_{b\in B}b.
\]
We call $B$ \textbf{dual-homogeneous} if $\s(B)=0$.
In particular, the Gale dual of any point configuration
is dual-homogeneous.

A partition $\mathcal P=(B_1,\ldots,B_p)$ of $B$ into
nonempty blocks is called \textbf{dual-homogeneous}
if each of its blocks is dual-homogeneous.
We define the \textbf{cost} of such a partition by
\[
\cost(\mathcal P)=\sum_{i=1}^p(\rk B_i-1).
\]
We then set
\[
\nu(B)=\min_{\mathcal P}\cost(\mathcal P),
\]
where the minimum is taken over all
dual-homogeneous partitions of $B$. 
A dual-homogeneous partition is called \textbf{optimal}
if its cost equals $\nu(B)$.
An optimal partition is called \textbf{minimal optimal}
if no two or more of its blocks can be merged without
increasing the cost.

The Furukawa--Ito formula then reads
\[
\defect(X_A)=m-1-\nu(B).
\]

As observed by Cattani and Dickenstein
\cite[Theorem~4.16]{CattaniDickenstein2022},
the equivalence of the two formulas thus reduces to the min--max identity
\[
\lambda(B)=\nu(B).
\]
They gave a combinatorial proof of the inequality
$\lambda(B)\leq\nu(B)$
\cite[Proposition~4.15]{CattaniDickenstein2022}.
In Proposition~\ref{prop:lambda-le-nu}, we give a direct
proof: the length of every non-splitting
flag is bounded above by the cost of every dual-homogeneous
partition. Thus, to establish the equality $\lambda(B)=\nu(B)$,
it suffices to find a non-splitting flag and a dual-homogeneous
partition whose length and cost coincide.

We use the following three auxiliary lemmas concerning non-splitting flags,
recalled in more detail in Section~\ref{subsubsec:flag-lemmas}. Recall that the contraction $B/F$ is obtained by projecting
$B\setminus F$ along the span $L(F)$
(see Section~\ref{subsubsec:deletion-contraction}).

\medskip
\noindent\textbf{Quotient by a flat}
(Lemma~\ref{lem:flat-quotient};
cf.~\cite[Lemma~3.3]{CattaniDickenstein2022}).
If a flat $F$ admits a non-splitting flag of length
$\rk F$, then
\[
\lambda(B)\geq\rk F+\lambda(B/F).
\]
Equality holds if $F$ belongs to a longest
non-splitting flag in $B$.
In particular, if $\lambda(B)>0$, contraction by the first
nonempty flat of such a flag decreases $\lambda$ by one.

\medskip
\noindent\textbf{Line avoidance}
(Lemma~\ref{lem:avoidance};
\cite[Lemma~22]{CurranCattani2007},
\cite[Lemma~3.4]{CattaniDickenstein2022}).
Let $B$ be dual-homogeneous and let $\ell\subseteq L(B)$
be a line. Then $B$ admits a longest non-splitting
flag whose last flat spans a subspace not containing $\ell$.

We generalize the line avoidance lemma to arbitrary
subspaces, giving an avoidance criterion in terms of
an optimal partition (Lemma~\ref{lem:subspace-avoidance}).
For planes, this criterion takes a particularly simple
form in terms of the minimal optimal partition:
a plane can be avoided if and only if it is not
contained in the span of any block
(Corollary~\ref{cor:plane-avoidance}).

\medskip
\noindent\textbf{Homogenization}
(Lemma~\ref{lem:homogenization};
\cite[Lemma~3.5]{CattaniDickenstein2022}).
If $\s(B)\ne 0$, adjoining $-\s(B)$ decreases $\lambda$ by one,
that is,
\[
\lambda(B\disj\{-\s(B)\})=\lambda(B)-1.
\]

In Section~\ref{subsec:main-lemmas}, we deduce both
the min--max theorem (Theorem~\ref{thm:min-max})
and the optimality criterion
(Theorem~\ref{thm:optimality}) from two lemmas:
the flag existence lemma and the splitting lemma,
proved in Sections~\ref{sec:gluing}
and~\ref{sec:splitting}, respectively.

\medskip
\noindent\textbf{Flag existence lemma}
(Lemma~\ref{lem:flag-existence}).
Suppose that a dual-homogeneous partition consists
of $\lambda$-non-defective blocks and satisfies the natural
rank inequalities expressing that merging any collection
of blocks does not decrease the cost.
We construct a non-splitting flag of length equal to
its cost.

Note that the existence of a partition satisfying these
conditions is not yet clear: a priori, an optimal partition
might contain $\lambda$-defective blocks.
This possibility is ruled out by the splitting lemma below.

Using Rado's theorem, a generalization of Hall's
marriage theorem (see Section~\ref{subsec:rado}),
we first find hyperplanes in the spans of the blocks
whose sum is direct.
By the line avoidance lemma, these hyperplanes can
be adjusted so that each becomes the span of the
last flat of a longest non-splitting flag in the
corresponding block, while their sum remains direct.

We then order the blocks so that the span of each block
has trivial intersection with the sum of the hyperplanes
of all earlier blocks.
This allows us to glue the non-splitting flags
of the individual blocks successively into a
non-splitting flag of the required length.

\begin{remark}
The flag existence lemma can also be proved directly by a
double induction on the total cost and the number
of blocks. The argument based on Rado's theorem is
more concise and also yields a criterion for the existence
of a longest non-splitting flag avoiding a given subspace
(Lemma~\ref{lem:subspace-avoidance})
and a reconstruction of the minimal optimal
partition from the spans of the last flats of longest
non-splitting flags
(Proposition~\ref{prop:reconstruction}).

In particular, we obtain a combinatorial proof
of the uniqueness of the minimal optimal partition,
originally established by Furukawa and Ito in
the language of Cayley decompositions
\cite[Theorem~5.1(4) and Remark~5.2]{FurukawaIto2021}.
\end{remark}

\medskip
\noindent\textbf{Splitting lemma}
(Lemma~\ref{lem:splitting}).
If a dual-homogeneous configuration $B$ is $\lambda$-defective,
i.e., $\lambda(B)<\rk B-1$, then it admits a
dual-homogeneous partition of cost strictly less
than $\rk B-1$.
\medskip

The proof is more involved and proceeds by induction
on the rank (Section~\ref{sec:splitting}).
We contract the first nonempty flat $F$ of a longest
non-splitting flag and choose a minimal optimal
partition of the quotient $B/F$.
By induction, its cost is $\lambda(B)-1$.

When lifting the blocks of this partition back
to $B\setminus F$, the sum of each lifted block
belongs to the line $L(F)$.
The key observation is that these sums can take
only two values: $0$ and $-\s(F)$.
This is established in Lemma~\ref{lem:block-sums}
using the flag existence lemma and the homogenization lemma.

Since $B$ is dual-homogeneous and we work in
characteristic zero, exactly one lifted block
has sum $-\s(F)$, while all the others are
dual-homogeneous.
Adjoining $F$ to this exceptional block makes it
dual-homogeneous and increases its cost by one
relative to the corresponding block of the quotient.

The remaining lifted blocks may have increased in
rank. However, Lemma~\ref{lem:block-sums} and the
induction hypothesis allow us to partition each of
them at the cost of the corresponding block of $B/F$.
The resulting partition of $B$ has cost exactly
$\lambda(B)$, completing the induction.

\medskip
\noindent\textbf{Use of generative AI.}
The initial proofs of the main results were obtained using large
language models. The author substantially reorganized the arguments
and refined them through further interaction with these models.
The author takes full responsibility for the content of this paper,
including the correctness of all proofs.

\medskip
\noindent\textbf{Acknowledgments.}
The author is grateful to Alexander Esterov for organizing
the seminar at which he first drew the author's attention
to dual defective configurations and their various
combinatorial descriptions.

The research leading to these results has received funding
from the Basic Research Program at the National Research
University Higher School of Economics.

\section{Main results}\label{sec:main-results}

\subsection{The min--max theorem}\label{subsec:main-min-max}

Our first main result is a combinatorial proof
of the following min--max theorem.

\begin{theorem}[Min--max theorem]
\label{thm:min-max}
For every nonempty dual-homogeneous vector
configuration $B$ without zero vectors, we have
\begin{equation}\label{eq:min-max}
\lambda(B)=\nu(B).
\end{equation}
\end{theorem}

Together with \cite[Theorems~2.7 and~3.8]
{CattaniDickenstein2022}, our combinatorial proof of this
theorem completes the direct combinatorial equivalence
of all four descriptions of dual defectivity.

\subsection{The optimality criterion}
\label{subsec:main-optimality}

Our second main result provides a criterion for optimality,
complementing \cite[Corollaries~4.12--4.13 and Remark~4]
{CattaniDickenstein2022}.
The criterion itself is new, even from the
algebro-geometric point of view.

\begin{theorem}[Optimality criterion]
\label{thm:optimality}
Let
\[
B=B_1\disj\cdots\disj B_p
\]
be a dual-homogeneous partition of a nonempty vector
configuration without zero vectors.
The partition is optimal if and only if both of the following hold.
\begin{enumerate}
\item Every $B_i$ is $\lambda$-non-defective.
\item For every nonempty $I\subseteq\{1,\ldots,p\}$,
\begin{equation}\label{eq:optimality-rank}
\sum_{i\in I}\rk B_i-\rk B_I\leq |I|-1,
\qquad
B_I=\bigsqcup_{i\in I}B_i.
\end{equation}
\end{enumerate}
\end{theorem}

We now reformulate this criterion in the language
of Furukawa--Ito Cayley decompositions.

Let $A=A_1*\cdots*A_p$ be a Cayley decomposition
of a non-pyramidal lattice point configuration $A$.
Let $\pi$ be an affine lattice projection of minimum kernel
dimension such that
\[
\pi(A)=\pi(A_1)*\cdots*\pi(A_p)
\]
is a Cayley decomposition of join type.
The decomposition is optimal precisely when
\[
p-1-\dim\ker\pi=\defect(X_A).
\]

For $J\subseteq\{1,\ldots,p\}$, put
\[
A_J=\bigsqcup_{j\in J}A_j,\qquad
W_J=\sum_{j\in J}L(A_j-A_j),
\]
with $W_{\varnothing}=0$.

\begin{corollary}[Optimality criterion for Cayley decompositions]
\label{cor:cayley-optimality}
With the above notation, the Cayley decomposition
$A=A_1*\cdots*A_p$ is optimal if and only if both of the following hold.
\begin{enumerate}
\item Each $\pi(A_i)$ is non-defective.
\item For every nonempty $I\subseteq\{1,\ldots,p\}$,
\begin{equation}\label{eq:cayley-optimality}
\dim\ker\pi-\dim(\ker\pi\cap W_{I^c})\leq |I|-1,
\end{equation}
where $I^c=\{1,\ldots,p\}\setminus I$.
\end{enumerate}
\end{corollary}

\begin{proof}[Proof of Corollary~\ref{cor:cayley-optimality}
from Theorem~\ref{thm:optimality}]
Let $B=B_1\disj\cdots\disj B_p$ be the corresponding
dual-homogeneous partition of a Gale dual of $A$.
By the Gale dual form of the Furukawa--Ito formula
(Corollary~\ref{cor:projection-cost}), the minimal
projection $\pi$ corresponds to a lifting $\iota$,
as shown in the following diagram:
\[
\begin{array}{ccc}
B_1\disj\cdots\disj B_p
&\xleftrightarrow{\text{Gale}}&
A_1*\cdots*A_p
\\[5pt]
\downarrow\scriptstyle\iota
&&\downarrow\scriptstyle\pi
\\[5pt]
\underbrace{\iota(B_1)\oplus\cdots\oplus\iota(B_p)}
_{\text{direct sum}}
&\xleftrightarrow{\text{Gale}}&
\underbrace{\pi(A_1)*\cdots*\pi(A_p)}
_{\text{join type}}.
\end{array}
\]
The same corollary ensures that the lifting $\iota$
preserves each block up to linear isomorphism,
while the join-type criterion
(Proposition~\ref{prop:join-direct-sum}) identifies
the lifted block with a Gale dual of the projected block:
\[
B_i\xrightarrow[\cong]{\iota}\iota(B_i)
\xleftrightarrow{\text{Gale}}\pi(A_i).
\]
This establishes the equivalence of conditions~1.

Since $\pi$ preserves the Cayley structure, we have
\[
\ker\pi\cap L(A_{I^c}-A_{I^c})
=\ker\pi\cap W_{I^c}.
\]
By the rank increase formula for lifted blocks
(Corollary~\ref{cor:restriction-lifting}), we obtain
\[
\begin{aligned}
\sum_{i\in I}\rk B_i-\rk B_I
&=\rk\iota(B_I)-\rk B_I\\
&=\dim\ker\pi-\dim(\ker\pi\cap W_{I^c}),
\end{aligned}
\]
which establishes the equivalence of conditions~2.

Finally, the Gale dual form of the Furukawa--Ito formula
(Corollary~\ref{cor:projection-cost},
equality~\eqref{eq:cost-defect}) shows that the Cayley
decomposition is optimal if and only if the corresponding
dual-homogeneous partition is optimal.
\end{proof}

\subsection{Reduction of the main theorems to two lemmas}
\label{subsec:main-lemmas}

In this subsection we prove that the main theorems follow from the inequality
$\lambda(B)\leq\nu(B)$
(Proposition~\ref{prop:lambda-le-nu})
and the following two lemmas.

\begin{lemma}[Flag existence lemma]
\label{lem:flag-existence}
Let $B=B_1\disj\cdots\disj B_p$ be a
dual-homogeneous partition of a nonempty configuration
without zero vectors.
Suppose that every $B_i$ is $\lambda$-non-defective and that
\[
\sum_{i\in I}\rk B_i-\rk B_I\leq |I|-1
\]
for every nonempty $I\subseteq\{1,\ldots,p\}$,
where $B_I=\bigsqcup_{i\in I}B_i$.
Then $B$ admits a non-splitting flag of length
\[
\sum_{i=1}^p(\rk B_i-1).
\]
\end{lemma}

\begin{lemma}[Splitting lemma]
\label{lem:splitting}
If $B$ is a nonempty $\lambda$-defective
dual-homogeneous configuration without zero vectors, then
\[
\nu(B)<\rk B-1.
\]
\end{lemma}

The flag existence lemma is proved in
Section~\ref{sec:gluing} using Rado's theorem.
The splitting lemma is proved in
Section~\ref{sec:splitting} by induction on the rank,
simultaneously establishing the min--max theorem.

\begin{proof}[Deduction of Theorems~\ref{thm:min-max}
and~\ref{thm:optimality} from the two lemmas]
It suffices to assume the splitting lemma in ranks
at most $\rk B$.

Let $\mathcal P=(B_1,\ldots,B_p)$ be an optimal
dual-homogeneous partition of $B$.
By the splitting lemma, each $B_i$ is
$\lambda$-non-defective: otherwise, splitting $B_i$
would decrease the cost.
Similarly, condition~2 of Theorem~\ref{thm:optimality}
must hold, since otherwise merging the blocks indexed
by $I$ would decrease the cost.

Conversely, for any dual-homogeneous partition
$\mathcal P$ satisfying conditions~1 and~2,
the flag existence lemma and
Proposition~\ref{prop:lambda-le-nu} give
\[
\nu(B)\leq\cost(\mathcal P)\leq\lambda(B)\leq\nu(B).
\]
Thus $\mathcal P$ is optimal, proving the optimality
criterion.

Since an optimal partition always exists and satisfies
these conditions, the same inequalities yield
the min--max identity.
\end{proof}

\begin{remark}[Characteristic of the ground field]
\label{rem:characteristic-zero}
The inequality $\lambda(B)\leq\nu(B)$,
the flag existence lemma, and
Lemma~\ref{lem:block-sums} remain valid for vector
configurations over an arbitrary field.

Characteristic zero is used only in the proof of
the splitting lemma, when we deduce that exactly one
lifted block has nonzero sum.

In positive characteristic, the splitting lemma and
the min--max identity may fail. Indeed, in Atsushi Ito's
example \cite[Example~4.5]{CattaniDickenstein2022},
the configuration $B=\mathbb F_2^3\setminus\{0\}$ satisfies
\[
\lambda(B)=1,\qquad \nu(B)=2.
\]
\end{remark}

\begin{remark}[Pyramidal configurations]
\label{rem:pyramids}
Let $B$ be a dual-homogeneous configuration containing
$q$ zero vectors, and let $B^\circ$ be obtained by
deleting them.

In every optimal partition of $B$, each zero vector
forms a separate block, since separating it from
any larger block decreases the cost by one.
Consequently, optimal partitions of $B$ correspond
to optimal partitions of $B^\circ$, and
\[
\nu(B)=\nu(B^\circ)-q=\lambda(B^\circ)-q,
\]
where $\lambda(\varnothing)=\nu(\varnothing)=0$.

If $B$ is a Gale dual of $A$, then
\cite[Theorem~3.10 and the subsequent discussion]
{CattaniDickenstein2022} gives
\[
\defect(X_A)=m-1-\lambda(B^\circ)+q
           =m-1-\nu(B).
\]
\end{remark}

\section{Preliminaries}\label{sec:preliminaries}

We regard point and vector configurations as finite
indexed families, possibly with repetitions.
Projections preserve the indexing, even when distinct
points or vectors have the same image.

Unless otherwise stated, we work with lattice configurations
and take linear spans over $\Q$.

\subsection{Gale duality}\label{subsec:gale}

We refer the reader to \cite[Sections~6.3--6.4]{Ziegler1995}
for a general introduction to Gale duality.
In this subsection we recall the lattice version.

\subsubsection{Linear Gale duality}\label{subsubsec:linear-gale}

A \textbf{vector configuration} is a finite indexed collection
of lattice vectors, not necessarily distinct. We regard each
vector configuration as lying in the lattice it generates. For a vector configuration $V$, we denote by
$\langle V\rangle_{\Z}$ the subgroup generated by its vectors.

Let $V=(v_1,\ldots,v_n)$ be a vector configuration generating
$\Z^d$.
Let $E=\Z^n$ be the lattice with basis $e_1,\ldots,e_n$ indexed
by the vectors of $V$, and let $E^*$ be its dual lattice
with dual basis $e_1^*,\ldots,e_n^*$.

Following \cite[Section~6.2]{Ziegler1995}, we define
the \textbf{lattice of linear dependencies}
\[
\operatorname{Dep}(V)
=
\left\{
u\in E:\sum_{i=1}^n u_i v_i=0
\right\}
\]
and the \textbf{lattice of values of linear functions}
\[
\operatorname{Val}(V)
=
\left\{
\sum_{i=1}^n f(v_i)e_i^*:f\in (\Z^d)^*
\right\}
\subset E^*.
\]
These lattices are annihilators of each other under the
canonical pairing between $E$ and $E^*$.

A vector configuration $B=(b_1,\ldots,b_n)$
generating its ambient lattice is called a
\textbf{Gale dual} of $V$ if
\[
\operatorname{Dep}(V)=\operatorname{Val}(B),
\qquad
\operatorname{Val}(V)=\operatorname{Dep}(B),
\]
where we use $E^*$ as the lattice indexed
by the vectors of $B$.

\begin{theorem}[{Gale duality, cf.\
\cite[Theorem~6.14]{Ziegler1995}}]
\label{thm:gale-duality}
A Gale dual $B$ of $V$ exists, has rank $m=n-d$,
and is unique up to a linear lattice isomorphism.
Gale duality is involutive: the configuration $B$
determines $V$ up to a linear lattice isomorphism.
\end{theorem}

To construct a Gale dual, choose a basis of
$\operatorname{Dep}(V)$ and arrange its elements
as the columns of an $n\times m$ matrix $G$.
The rows of $G$ form a realization of $B$ in $\Z^m$:
\[
G=
\underbrace{
\begin{pmatrix}
g_{11}&\cdots&g_{1m}\\
\vdots&\ddots&\vdots\\
g_{n1}&\cdots&g_{nm}
\end{pmatrix}
}_{\text{columns: basis of }\operatorname{Dep}(V)}
\quad
\begin{array}{l}
\longleftarrow b_1\\
\vdots\\
\longleftarrow b_n
\end{array}
\]

\subsubsection{Affine Gale duality}\label{subsubsec:affine-gale}

A \textbf{point configuration} is a nonempty finite indexed
collection of lattice points, not necessarily distinct. We regard
each point configuration as lying in the affine lattice it generates.
Its dimension is the rank of this lattice.
For a point configuration $A$, we write
\[
A-A=\{a-a':a,a'\in A\}.
\]
We say that $A$ \textbf{affinely generates} $\Z^d$ if
\[
\langle A-A\rangle_{\Z}=\Z^d.
\]

Let $A=(a_1,\ldots,a_n)$ be a point configuration affinely
generating $\Z^d$. As above, let $E=\Z^n$ be the coefficient
lattice and $E^*$ its dual.
The \textbf{Gale dual} of $A$ is the Gale dual of the homogenized
vector configuration
\[
\widehat A=((a_1,1),\ldots,(a_n,1)).
\]
Cf.~\cite[Definition~6.17]{Ziegler1995}.

We write $\operatorname{Dep}(A)$ and $\operatorname{Val}(A)$
for $\operatorname{Dep}(\widehat A)$ and
$\operatorname{Val}(\widehat A)$, respectively. Explicitly,
\[
\operatorname{Dep}(A)
=
\left\{
u\in E:
\sum_{i=1}^n u_i a_i=0,\quad
\sum_{i=1}^n u_i=0
\right\}
\]
is the \textbf{lattice of affine dependencies}, and
\[
\operatorname{Val}(A)
=
\left\{
\sum_{i=1}^n f(a_i)e_i^*:
f\colon\Z^d\to\Z\text{ is affine}
\right\}
\]
is the \textbf{lattice of values of affine functions}.

A vector configuration $B=(b_1,\ldots,b_n)$ is called
\textbf{dual-homogeneous} if
\[
\sum_{i=1}^n b_i=0.
\]

\begin{corollary}
\label{cor:affine-gale-duality}
Gale duality establishes a correspondence between
point configurations up to affine lattice isomorphism
and nonempty dual-homogeneous vector configurations
up to linear lattice isomorphism.

In particular, the Gale dual $B$ of a $d$-dimensional
point configuration $A$ with $n$ points has rank
$m=n-d-1$, and
\[
\operatorname{Dep}(A)=\operatorname{Val}(B),
\qquad
\operatorname{Val}(A)=\operatorname{Dep}(B).
\]
\end{corollary}
\subsubsection{Deletion and contraction}\label{subsubsec:deletion-contraction}

Let $V=(v_1,\ldots,v_n)$ generate a lattice $\Z^d$, and let
$I\subseteq\{1,\ldots,n\}$. Put $V_I=(v_i)_{i\in I}$.

The \textbf{deletion} of $V$ by $I$ is the configuration
\[
V\setminus I=(v_j)_{j\notin I}.
\]
The \textbf{contraction} of $V$ by $I$, denoted by $V/I$,
is the image of $V\setminus I$ under the natural projection
\[
\Z^d\longrightarrow \Z^d/(\Z^d\cap L(V_I)).
\]

\begin{lemma}[{Cf.~\cite[Section~6.3(d)]{Ziegler1995}}]
\label{lem:deletion-contraction}
Gale duality interchanges deletion and contraction.
Namely, if $V$ and $B$ are Gale dual, then so are
\[
V\setminus I\quad\text{and}\quad B/I,
\]
as well as
\[
V/I\quad\text{and}\quad B\setminus I.
\]
\end{lemma}

For point configurations, we obtain the following
immediate consequence.

\begin{corollary}
\label{cor:affine-deletion-contraction}
Let $A$ be a point configuration with Gale dual $B$,
and let $I$ be a proper subset of their common index set.
Then the Gale dual of $A\setminus I$ is $B/I$.

Conversely, $B\setminus I$ is the Gale dual of a point
configuration if and only if $B_I$ is dual-homogeneous.
In this case, the corresponding point configuration
is obtained by projecting $A\setminus I$ along
$L(A_I-A_I)$.
\end{corollary}

\subsubsection{Projection and lifting}\label{subsubsec:projection-lifting}

Let $V=(v_1,\ldots,v_n)$ be a vector configuration
generating a lattice $\Z^d$.

A \textbf{projection} of $V$ is its image under a
surjective lattice homomorphism
\[
\pi\colon \Z^d\to\Z^{d-c}.
\]
We use the same notation for its linear extension
to $\Q$.
A \textbf{lifting} of $V$ is a vector configuration
$\widetilde V=\iota(V)$ together with a projection onto $V$.
Up to a lattice isomorphism, a lifting has the form
\[
\widetilde V=\iota(V) =((v_1,h_1),\ldots,(v_n,h_n)),
\qquad h_i\in\Z^c,
\]
where $c$ is the rank increase.

Projections and liftings are considered up to lattice
isomorphisms commuting with the corresponding maps. The following is an immediate consequence of
Theorem~\ref{thm:gale-duality}.

\begin{lemma}[Projection--lifting correspondence]
\label{lem:projection-lifting}
Let $V$ and $B$ be Gale dual vector configurations.
Gale duality establishes a one-to-one correspondence
between projections of $V$ and liftings of $B$,
as well as between liftings of $V$ and projections of $B$.

A projection of rank drop $c$ corresponds to a lifting
of rank increase $c$.
\end{lemma}

For point configurations, projections and liftings
are defined analogously, using affine lattice maps
instead of linear ones.

\begin{corollary}[Affine projection--lifting correspondence]
\label{cor:affine-projection-lifting}
Let $A=(a_1,\ldots,a_n)$ be a point configuration
with Gale dual $B=(b_1,\ldots,b_n)$.
Gale duality gives the following bijections.
\begin{enumerate}
\item Affine projections of $A$ correspond to dual-homogeneous
liftings of $B$, i.e., liftings of the form
\[
\widetilde B=((b_1,h_1),\ldots,(b_n,h_n)),
\qquad
\sum_{i=1}^n h_i=0;
\]

\item Affine liftings of $A$, i.e., configurations
of the form
\[
\widetilde A=((a_1,h_1),\ldots,(a_n,h_n)),
\]
correspond to linear projections of $B$.
\end{enumerate}
An affine projection decreasing the dimension by $c$
corresponds to a lifting increasing the rank by $c$,
and vice versa.
\end{corollary}

\begin{corollary}[Rank increase of a lifted block]
\label{cor:restriction-lifting}
Let $\pi$ be a projection of a vector configuration $V$
and $\iota$ the corresponding lifting of its Gale dual $B$.
For any subset $I$ of their common index set,
with $I^c$ denoting its complement, we have
\[
\rk\iota(B_I)-\rk B_I
=
\dim\ker\pi-
\dim\bigl(\ker\pi\cap L(V_{I^c})\bigr).
\]

For an affine projection $\pi$ of a point configuration $A$,
the corresponding formula is
\[
\rk\iota(B_I)-\rk B_I
=
\dim\ker\pi-
\dim\bigl(\ker\pi\cap L(A_{I^c}-A_{I^c})\bigr).
\]
\end{corollary}

\begin{proof}
By the deletion--contraction correspondence
(Lemma~\ref{lem:deletion-contraction}),
the restriction of the lifting to $B_I$ corresponds
to the projection $\overline\pi$ in the following
commutative diagram:
\[
\begin{array}{ccc}
L(V)
&\xrightarrow{\pi}&
L(\pi(V))
\\[4pt]
\Big\downarrow && \Big\downarrow
\\[4pt]
L(V)/L(V_{I^c})
&\xrightarrow{\overline\pi}&
L(\pi(V))/L(\pi(V_{I^c})).
\end{array}
\]
The vertical arrows are the natural quotient maps.

By the projection--lifting correspondence
(Lemma~\ref{lem:projection-lifting}),
the rank increase of $B_I$ equals the dimension
of the kernel of $\overline\pi$.
Since
\[
\ker\overline\pi\cong
\frac{\ker\pi}{\ker\pi\cap L(V_{I^c})},
\]
we obtain the first formula.
The affine version follows by homogenization.
\end{proof}

\subsubsection{Gale duality and Cayley decompositions}
\label{subsubsec:gale-cayley}

Let $A$ be a point configuration and $B$ its Gale dual.
Consider a partition
\[
A=A_1\disj\cdots\disj A_p
\]
into nonempty subconfigurations and the corresponding partition
\[
B=B_1\disj\cdots\disj B_p.
\]
We say that the partition of $A$ defines a
\textbf{Cayley decomposition} if an affine lattice map sends
each $A_i$ to the corresponding vertex of a standard
$(p-1)$-dimensional simplex.
Equivalently, $A$ is affinely isomorphic to a configuration
of the form
\[
\bigcup_{i=1}^p(\{e_i\}\times A_i),
\]
where the $e_i$ are the standard basis vectors in $\Z^p$.
We use the usual notation $A=A_1*\cdots*A_p$ for this form.

\begin{proposition}[{Cf.~\cite[Section~4.1,
Equations~(4.9)--(4.10)]{CattaniDickenstein2022}}]
\label{prop:cayley-balanced}
The partition of $A$ defines a Cayley decomposition if and
only if every corresponding Gale block $B_i$ is
dual-homogeneous.
\end{proposition}

A partition into dual-homogeneous subconfigurations is called
a \textbf{dual-homogeneous partition}. A Cayley decomposition is said to be \textbf{of join type}
if the direction spaces
\[
L(A_1-A_1),\ldots,L(A_p-A_p)
\]
are in direct sum, or equivalently if
\[
\dim A=p-1+\sum_{i=1}^p\dim A_i.
\]
See \cite[Section~2.2]{FurukawaIto2021} and
\cite[Definition~4.2]{CattaniDickenstein2022}.

\begin{proposition}[{Join-type criterion,
cf.~\cite[Section~4.1]{CattaniDickenstein2022}}]
\label{prop:join-direct-sum}
A Cayley decomposition $A=A_1*\cdots*A_p$ is of join type
if and only if the linear spans of the corresponding
blocks of its Gale dual are in direct sum:
\[
L(B)=L(B_1)\oplus\cdots\oplus L(B_p).
\]
In this case, $B_i$ is a Gale dual of $A_i$
for every $i=1,\ldots,p$.
\end{proposition}

\begin{corollary}[{Gale dual form of the Furukawa--Ito formula;
cf.~\cite[Proposition~4.7]{CattaniDickenstein2022}}]
\label{cor:projection-cost}
Let $A=A_1*\cdots*A_p$ be a Cayley decomposition
and $B=B_1\disj\cdots\disj B_p$ the corresponding
dual-homogeneous partition of its Gale dual.

An affine lattice projection $\pi$ of minimal kernel dimension
such that
\[
\pi(A)=\pi(A_1)*\cdots*\pi(A_p)
\]
is of join type corresponds, under Gale duality,
to a dual-homogeneous lifting $\iota$ satisfying
\[
L(\iota(B))=L(\iota(B_1))\oplus\cdots\oplus L(\iota(B_p)),
\qquad
\rk\iota(B_i)=\rk B_i
\quad\text{for all }i.
\]
In this case, each $\iota(B_i)$ is linearly isomorphic
to $B_i$, and
\[
\dim\ker\pi=\sum_{i=1}^p\rk B_i-\rk B.
\]
Consequently,
\begin{equation}\label{eq:cost-defect}
p-1-\dim\ker\pi=\rk B-1-\sum_{i=1}^p(\rk B_i-1).
\end{equation}
\end{corollary}

\begin{proof}
By the affine projection--lifting correspondence
(Corollary~\ref{cor:affine-projection-lifting})
and the join-type criterion
(Proposition~\ref{prop:join-direct-sum}), minimizing the kernel dimension
of $\pi$ is equivalent to minimizing the rank of a
dual-homogeneous lifting $\iota$ whose block spans
are in direct sum.

For any such lifting, we have
\[
\rk\iota(B)=\sum_{i=1}^p\rk\iota(B_i)
\geq\sum_{i=1}^p\rk B_i.
\]
To attain equality, place each block $B_i$ in its own
summand of the direct sum and consider the projection
\[
\bigoplus_{i=1}^p\langle B_i\rangle_{\Z}
\longrightarrow \langle B\rangle_{\Z},
\qquad
(x_1,\ldots,x_p)\longmapsto x_1+\cdots+x_p.
\]
This projection maps each copy isomorphically
onto the original block.
Thus we obtain a dual-homogeneous lifting of rank
$\sum_{i=1}^p\rk B_i$.

By minimality, the lifting $\iota$ has exactly this rank.
Consequently, $\rk\iota(B_i)=\rk B_i$ for every $i$, and
\[
\dim\ker\pi=\rk\iota(B)-\rk B
=\sum_{i=1}^p\rk B_i-\rk B.
\]
The remaining identity follows immediately.
\end{proof}

\subsection{Non-splitting flags}\label{subsec:flags}

Following \cite{CurranCattani2007,CattaniDickenstein2022},
we recall that a \textbf{non-splitting flag} in a vector
configuration $B$ without zero vectors is a chain of flats
\[
\varnothing=F_0\subsetneq F_1\subsetneq\cdots\subsetneq F_k,
\qquad \rk F_j=j,
\]
satisfying
\[
\s(F_j)\notin L(F_{j-1})
\qquad\text{for }j=1,\ldots,k.
\]
Here a \textbf{flat} is a subconfiguration $F$ satisfying
$F=B\cap L(F)$.

Let $\lambda(B)$ denote the maximal length of a
non-splitting flag in $B$, or zero if no such flag
of positive length exists.

Clearly, $\lambda(B)\leq\rk B$, and if $B$ is nonempty
and dual-homogeneous, then $\lambda(B)\leq\rk B-1$.

\subsubsection{Auxiliary lemmas}
\label{subsubsec:flag-lemmas}

\begin{lemma}[{Quotient by a flat,
cf.~\cite[Lemma~3.3]{CattaniDickenstein2022}}]
\label{lem:flat-quotient}
Let $F$ be a flat of a vector configuration $B$
without zero vectors. If $\lambda(F)=\rk F$, then
\[
\lambda(B)\geq\rk F+\lambda(B/F).
\]
Moreover, if $F$ belongs to a longest non-splitting
flag in $B$, then equality holds.
\end{lemma}

\begin{proof}
The argument is identical to that of
\cite[Lemma~3.3]{CattaniDickenstein2022},
where contraction is along a rank-one flat.
\end{proof}

\begin{lemma}[{Line avoidance,
\cite[Lemma~22]{CurranCattani2007}}]
\label{lem:avoidance}
Let $B$ be a dual-homogeneous vector configuration without
zero vectors and let $\ell\subseteq L(B)$ be a line.
If $B$ admits a non-splitting flag of length $k$,
then it admits a non-splitting flag
$\varnothing=F_0\subsetneq\cdots\subsetneq F_k$ such that
\[
L(F_k)\cap\ell=\{0\}.
\]
\end{lemma}

For a vector configuration $B$ with $\s(B)\neq0$,
we define its \textbf{homogenization} as
\[
B^{\mathrm H}=B\disj\{-\s(B)\}.
\]
Clearly, $B^{\mathrm H}$ is dual-homogeneous and
has the same rank as $B$.

\begin{lemma}[{Homogenization,
\cite[Lemma~3.5]{CattaniDickenstein2022}}]
\label{lem:homogenization}
Let $B$ be a vector configuration without zero vectors
with $\s(B)\neq0$. Then
\[
\lambda(B)=\lambda(B^{\mathrm H})+1.
\]
\end{lemma}

\begin{remark}
Although the cited papers work in characteristic
zero, the proofs of Lemmas~\ref{lem:avoidance}
and~\ref{lem:homogenization} remain valid over
an arbitrary field.
\end{remark}

\subsection{Rado's theorem}
\label{subsec:rado}

Rado's theorem generalizes Hall's marriage theorem
to matroids. We recall it in the following
linear-algebraic case
(see, e.g., \cite[Theorem~11.2.2]{Oxley2011}
for the general matroidal version).

\begin{theorem}[Rado's theorem]
\label{thm:rado}
Let $V_1,\ldots,V_p$ be subspaces of a
finite-dimensional vector space $V$, and let
$t_1,\ldots,t_p$ be nonnegative integers.

There exist subspaces $H_i\subseteq V_i$
with $\dim H_i=t_i$ such that their sum is direct
if and only if
\[
\dim\left(\sum_{i\in I}V_i\right)
\geq\sum_{i\in I}t_i
\]
for every $I\subseteq\{1,\ldots,p\}$.
\end{theorem}

\subsection{The inequality \texorpdfstring{$\lambda(B)\leq\nu(B)$}{lambda(B) <= nu(B)}}
\label{subsec:flag-upper-bound}

We give a short direct proof of the inequality established in
\cite[Proposition~4.15]{CattaniDickenstein2022}. 

\begin{proposition}
\label{prop:lambda-le-nu}
Let $B$ be a nonempty dual-homogeneous vector configuration
without zero vectors. For every non-splitting flag of length $k$
and every dual-homogeneous partition $\mathcal P$ of $B$,
\[
k\leq\cost(\mathcal P).
\]
In particular, $\lambda(B)\leq\nu(B)$.
\end{proposition}

\begin{proof}
Let $\mathcal P=(B_1,\ldots,B_p)$ be a dual-homogeneous
partition of $B$ and let
\[
\varnothing=F_0\subsetneq\cdots\subsetneq F_k
\]
be a non-splitting flag.

Since
\[
\s(F_j)=\sum_{i=1}^p\s(B_i\cap F_j)
\notin L(F_{j-1}),
\]
for each $j=1,\ldots,k$ we can choose an index $i=i(j)$ such that
\[
v_j:=\s(B_i\cap F_j)\in L(F_j)\setminus L(F_{j-1}).
\]
In particular, $v_1,\ldots,v_k$ are linearly independent. For this
choice of $i$ we have
\[
\rk(B_i\cap F_{j-1})
<
\rk(B_i\cap F_j)
<
\rk B_i.
\]
Indeed, the first inequality follows from $v_j\notin L(F_{j-1})$.
Equality in the second would imply $B_i\subseteq F_j$, since
$F_j$ is a flat, and hence $v_j=\s(B_i)=0$, a contradiction.

Thus each index $i$ can be chosen at most $\rk B_i-1$
times, and consequently
\[
k\leq\sum_{i=1}^p(\rk B_i-1)=\cost(\mathcal P).
\]
If equality holds, each index $i$ is chosen exactly $\rk B_i-1$ times.
\end{proof}

\section{Proof of the flag existence lemma}
\label{sec:gluing}

We restate the flag existence lemma for convenience.

\begin{restatedflagexistence}[Flag existence lemma]
Let $B=B_1\disj\cdots\disj B_p$ be a
dual-homogeneous partition of a nonempty vector
configuration without zero vectors.
Suppose that every $B_i$ is $\lambda$-non-defective and that
\[
\sum_{i\in I}\rk B_i-\rk B_I\leq |I|-1
\]
for every nonempty $I\subseteq\{1,\ldots,p\}$,
where $B_I=\bigsqcup_{i\in I}B_i$.
Then $B$ admits a non-splitting flag of length
\[
\sum_{i=1}^p(\rk B_i-1).
\]
\end{restatedflagexistence}

\begin{proof}[Proof of Lemma~\ref{lem:flag-existence}]
We use the notation
\[
\alpha_i=\rk B_i-1,\qquad
\alpha=\sum_{i=1}^p\alpha_i,\qquad
\alpha_I=\sum_{i\in I}\alpha_i.
\]
In this notation, the rank inequalities in the lemma
take the form
\begin{equation}\label{eq:rank-condition}
\rk B_I\geq\alpha_I+1.
\end{equation}

We proceed in four steps.\\
\medskip
\noindent\textbf{Step 1. Choosing hyperplanes.}
By \eqref{eq:rank-condition} and Rado's theorem
(Theorem~\ref{thm:rado}), there exist hyperplanes
$H_i^0\subseteq L(B_i)$ whose sum
\[
H_1^0+\cdots+H_p^0
\]
is direct.

\medskip
\noindent\textbf{Step 2. Adjusting the hyperplanes.}
We claim that the hyperplanes $H_i\subseteq L(B_i)$
can be chosen so that
\begin{enumerate}
\item the sum $H_1+\cdots+H_p$ is direct, and
\item each $H_i$ is the span of the last flat of
a longest non-splitting flag in $B_i$.
\end{enumerate}

Indeed, since
\[
H_1^0\cap\sum_{j=2}^p H_j^0=\{0\}
\]
and $H_1^0$ is a hyperplane in $L(B_1)$, we have
\[
\dim\left(L(B_1)\cap\sum_{j=2}^p H_j^0\right)\leq 1.
\]
Using the line avoidance lemma
(Lemma~\ref{lem:avoidance}) if necessary, we can choose
a longest non-splitting flag in $B_1$ whose last flat
spans a hyperplane $H_1$ satisfying
\[
H_1\cap\sum_{j=2}^p H_j^0=\{0\}.
\]
Replacing $H_1^0$ by $H_1$ thus preserves
the directness of the sum.

Repeating the same procedure successively for
the remaining hyperplanes, we obtain the
desired hyperplanes $H_1,\ldots,H_p$.

\medskip
\noindent\textbf{Step 3. Ordering the blocks.}
We claim that the blocks can be ordered so that
\begin{equation}\label{eq:gluing-order}
L(B_i)\cap\sum_{j<i}H_j=\{0\}
\end{equation}
for every $i=1,\ldots,p$.

Indeed, for every nonempty set of indices $I$,
we have
\[
\dim\left(\sum_{i\in I}L(B_i)\right)
\geq \alpha_I+1
>
\dim\left(\sum_{i\in I}H_i\right).
\]
Consequently, there exists $i\in I$ such that
\[
L(B_i)\not\subseteq\sum_{j\in I}H_j.
\]
Since $H_i$ is a hyperplane in $L(B_i)$, this implies
\[
L(B_i)\cap\left(\sum_{j\in I}H_j\right)=H_i.
\]
By the directness of the sum of the $H_j$, we obtain
\[
L(B_i)\cap\left(\sum_{j\in I\setminus\{i\}}H_j\right)
=\{0\}.
\]

Starting with $I=\{1,\ldots,p\}$, we choose this block
to be the last among the blocks indexed by $I$,
remove its index from $I$, and repeat the argument.
This gives the required ordering.

\medskip
\noindent\textbf{Step 4. Gluing the flags.}
For each $i$, choose a longest non-splitting flag
\[
\varnothing=F_{i,0}\subsetneq F_{i,1}
\subsetneq\cdots\subsetneq F_{i,\alpha_i}
\]
in $B_i$ such that $L(F_{i,\alpha_i})=H_i$.
If $\alpha_i=0$, this is the flag consisting of the empty flat.

Consider the sequence of flats
\[
G_{i,k}
=
B\cap\bigl(H_1+\cdots+H_{i-1}+L(F_{i,k})\bigr),
\]
where $i=1,\ldots,p$ and $k=1,\ldots,\alpha_i$,
ordered lexicographically.

Write $P_i=H_1+\cdots+H_{i-1}$. Since the sum of the $H_j$
is direct, $\rk G_{i,k}=\sum_{j<i}\alpha_j+k$.
Thus the sequence forms a flag of length $\alpha$.

By \eqref{eq:gluing-order}, each $G_{i,k}$ intersects
$B_i$ in $F_{i,k}$ and contains no vectors of later blocks.
For $j<i$, its intersection with $B_j$ is either
$B_j\cap H_j$ or all of $B_j$, so its contribution
to the sum is zero modulo $P_i$.

Thus, modulo $P_i$, the successive spans and vector sums
coincide with those of the local non-splitting flag in $B_i$.
Hence the resulting flag is non-splitting and has
the required length $\alpha$.
\end{proof}

\section{Proof of the splitting lemma}
\label{sec:splitting}

We prove the splitting lemma by induction on the rank.
The idea is to contract the first nonempty flat of a longest
non-splitting flag, choose a minimal optimal partition
of the quotient, and lift its blocks back to the
original configuration.
We first establish the properties of minimal optimal
partitions and their lifts needed for this construction.

\subsection{Minimal optimal partitions}

Recall that an optimal dual-homogeneous partition is
called minimal optimal if no two or more of its blocks
can be merged without increasing the cost.
Clearly, every nonempty dual-homogeneous configuration
admits a minimal optimal partition.

\begin{proposition}[{Minimal optimal partitions;
cf.~\cite[Corollary~4.13]{CattaniDickenstein2022}}]
\label{prop:minimal-optimal}
Let $B=B_1\disj\cdots\disj B_p$ be a minimal optimal
dual-homogeneous partition of a nonempty vector
configuration without zero vectors.
Then
\begin{equation}\label{eq:minimal-optimal-rank}
\rk B_I\geq\alpha_I+2
\qquad\text{for every }I\text{ with }|I|\geq 2,
\end{equation}
where $\alpha_I=\sum_{i\in I}(\rk B_i-1)$.
In particular,
\[
L(B_i)\cap L(B_j)=\{0\}
\qquad(i\ne j).
\]
\end{proposition}

\begin{proof}
Merging the blocks indexed by $I$ changes the cost
by $\rk B_I-1-\alpha_I$.
This quantity is strictly positive whenever
$|I|\geq 2$, by minimal optimality.
For $I=\{i,j\}$, the strengthened inequality gives
\[
\rk B_{\{i,j\}}\geq\rk B_i+\rk B_j,
\]
which implies that $L(B_i)\cap L(B_j)=\{0\}$.
\end{proof}

\subsection{Almost dual-homogeneous lifts}
\label{subsec:almost-dual-homogeneous}

Although the lifted blocks of a minimal optimal
partition of the quotient need not be dual-homogeneous,
we will show that their sums are particularly simple.

\begin{lemma}[Almost dual-homogeneous lifts]
\label{lem:block-sums}
Let $B$ be a dual-homogeneous vector configuration
without zero vectors, and let $F$ be the first nonempty flat
of a longest non-splitting flag of positive length in $B$.

Let $D=B/F$ and consider a minimal optimal partition
\[
D=D_1\disj\cdots\disj D_p.
\]
Assume that every block $D_i$ is $\lambda$-non-defective.
We write
\[
\beta_i=\rk D_i-1,\qquad
\beta=\sum_{i=1}^p \beta_i,
\]
and, for every nonempty $I\subseteq\{1,\ldots,p\}$,
\[
D_I=\bigsqcup_{i\in I}D_i,
\qquad
\beta_I=\sum_{i\in I}\beta_i.
\]

Let $C_i$ be the lifts of the blocks $D_i$ to
$B\setminus F$, so that
\[
B=F\disj C_1\disj\cdots\disj C_p.
\]
Then
\begin{equation}\label{eq:lifted-block-sums}
\s(C_i)\in\{0,-\s(F)\}
\qquad\text{for every }i.
\end{equation}
Moreover, if $\s(C_i)=0$, then
\begin{equation}\label{eq:lifted-block-lambda}
\lambda(C_i)=\lambda(D_i)=\beta_i.
\end{equation}
\end{lemma}

\begin{remark}
Even when a lifted block $C_i$ is dual-homogeneous,
the equality $\rk C_i=\rk D_i$ need not hold.
Let $e_0,e_1,e_2$ be the standard basis vectors
of $\Z^3$, and consider $B=F\disj C_1\disj C_2$,
where
\[
F=\{e_0\},\qquad
C_1=\{e_2,-e_2-e_0\},\qquad
C_2=\{\pm e_1,\pm(e_1+e_0)\}.
\]
The partition into $F\disj C_1$ and the two pairs
of opposite vectors in $C_2$ has cost one.
Thus $\lambda(B)=\nu(B)=1$, and $F$ is the first
nonempty flat of a longest non-splitting flag.

The images $D_1,D_2$ form a minimal optimal partition
of $B/F$ of cost zero. However,
\[
\rk C_2=2,\qquad \rk D_2=1,\qquad
\lambda(C_2)=\lambda(D_2)=0.
\]
Thus $C_2$ is $\lambda$-defective, although $D_2$
is $\lambda$-non-defective.
\end{remark}

\begin{proof}[Proof of Lemma~\ref{lem:block-sums}]

If $p=1$, then $\s(C_1)=-\s(F)\ne 0$,
and both assertions are immediate.
Hence we may assume that $p\geq 2$

By the rank inequalities for minimal optimal partitions
(Proposition~\ref{prop:minimal-optimal}), we have
\[
\rk D_I\geq \beta_I+2
\qquad\text{for }|I|\geq 2,
\]
and
\[
L(D_i)\cap L(D_j)=\{0\}
\qquad(i\ne j).
\]

Since every $D_i$ is $\lambda$-non-defective by assumption,
the flag existence lemma (Lemma~\ref{lem:flag-existence})
and the inequality $\lambda\leq\nu$
(Proposition~\ref{prop:lambda-le-nu})
give $\lambda(D)=\beta$.
Together with the flat quotient lemma
(Lemma~\ref{lem:flat-quotient}), this yields
\[
\beta=\lambda(D)=\lambda(B)-1.
\]

Since $D_i$ is dual-homogeneous and is obtained
from $C_i$ by quotienting along $L(F)$, we have
\[
\s(C_i)\in L(F),
\qquad
\rk(F\disj C_i)=\beta_i+2.
\]
Moreover, since the spans of distinct blocks intersect
trivially, every
$D_i$ is a flat of $D$, and hence every $F\disj C_i$
is a flat of $B$.

\medskip
\noindent\textbf{Step 1. Computing $\lambda(F\disj C_i)$.}
We claim that
\begin{equation}\label{eq:splitting-bound-G}
\lambda(F\disj C_i)=\beta_i+1
\qquad\text{for every }i.
\end{equation}

Since $\lambda(F)=1$ and $(F\disj C_i)/F=D_i$,
the flat quotient lemma (Lemma~\ref{lem:flat-quotient}) gives
\[
\lambda(F\disj C_i)\geq 1+\lambda(D_i)=\beta_i+1.
\]

Note that $F\disj C_i$ need not be dual-homogeneous,
so the upper bound is not automatic.
Suppose, to the contrary, that $F\disj C_i$ admits
a non-splitting flag of length $\beta_i+2$,
equal to its rank.

To derive a contradiction, we use the flag existence
lemma (Lemma~\ref{lem:flag-existence}) to construct
a non-splitting flag of length $\beta-\beta_i$
in the contraction
\[
B/(F\disj C_i)=D/D_i.
\]

Let us verify its hypotheses for the dual-homogeneous
partition of $D/D_i$ into the images of the blocks
$D_j$, $j\ne i$.
By Proposition~\ref{prop:minimal-optimal},
the spans of distinct blocks intersect trivially.
Hence the images of the remaining blocks are
isomorphic to the original blocks and are therefore
$\lambda$-non-defective.

Moreover, by the rank inequalities for minimal optimal
partitions (Proposition~\ref{prop:minimal-optimal}),
for every nonempty $J\subseteq\{1,\ldots,p\}\setminus\{i\}$
the rank of the union of their images is
\begin{align*}
\rk(D_{J\cup\{i\}}/D_i)
&=\rk D_{J\cup\{i\}}-\rk D_i\\
&\geq\beta_J+\beta_i+2-(\beta_i+1)\\
&=\beta_J+1.
\end{align*}
Thus the hypotheses of the flag existence lemma
are satisfied, and
\[
\lambda\bigl(B/(F\disj C_i)\bigr)\geq\beta-\beta_i.
\]

By the flat quotient lemma, we obtain
\[
\lambda(B)\geq
\beta_i+2+\lambda\bigl(B/(F\disj C_i)\bigr)
\geq\beta+2,
\]
contradicting $\lambda(B)=\beta+1$.
This proves \eqref{eq:splitting-bound-G}.

\medskip
\noindent\textbf{Step 2. The sums of the lifted blocks.}
We show that
\[
\s(C_i)\in\{0,-\s(F)\}
\qquad\text{for every }i.
\]
Fix an index $i$.
If $\s(F\disj C_i)=0$, then
\[
\s(C_i)=-\s(F).
\]

Otherwise, by the homogenization lemma
(Lemma~\ref{lem:homogenization}) and
\eqref{eq:splitting-bound-G}, we have
\begin{equation}\label{eq:splitting-bound-H}
\lambda\bigl((F\disj C_i)^{\mathrm H}\bigr)=\beta_i.
\end{equation}

Since $\s(C_i)\in L(F)$, the configuration
\[
F\disj\{-\s(F\disj C_i)\}
\]
is a rank-one flat of the homogenized configuration.
Its sum is
\[
\s(F)-\s(F\disj C_i)=-\s(C_i).
\]

If $\s(C_i)\ne 0$, this rank-one flat has nonzero sum.
Moreover, contracting the homogenized configuration
by this flat gives $D_i$.
By the flat quotient lemma (Lemma~\ref{lem:flat-quotient}),
\[
\lambda\bigl((F\disj C_i)^{\mathrm H}\bigr)
\geq 1+\lambda(D_i)=\beta_i+1,
\]
contradicting \eqref{eq:splitting-bound-H}.

Hence $\s(C_i)=0$ whenever $\s(F\disj C_i)\ne 0$.
This proves \eqref{eq:lifted-block-sums}.

\medskip
\noindent\textbf{Completion of the proof.}
It remains to show that every dual-homogeneous lifted
block $C_i$ satisfies $\lambda(C_i)=\lambda(D_i)$,
as asserted in \eqref{eq:lifted-block-lambda}.
Suppose that $\s(C_i)=0$. Then
\[
(F\disj C_i)^{\mathrm H}
=C_i\disj\bigl(F\disj\{-\s(F)\}\bigr).
\]
The configuration $(F\disj C_i)^{\mathrm H}$ is obtained
from $C_i$ by adjoining the rank-one dual-homogeneous
configuration $F\disj\{-\s(F)\}$.
Thus the sums of vectors contained in any subspace
are the same for both configurations, and hence
so are the spans of their non-splitting flags.

Thus, by \eqref{eq:splitting-bound-H},
\[
\lambda(C_i)
=\lambda\bigl((F\disj C_i)^{\mathrm H}\bigr)
=\beta_i = \lambda (D_i).
\]
This completes the proof.
\end{proof}

\subsection{Proof of the splitting lemma}
\label{subsec:splitting-proof}

We restate the splitting lemma for convenience.

\begin{restatedsplitting}[Splitting lemma]
If $B$ is a nonempty $\lambda$-defective
dual-homogeneous configuration without zero vectors, then
\[
\nu(B)<\rk B-1.
\]
\end{restatedsplitting}

\begin{proof}[Proof of Lemma~\ref{lem:splitting}]
We proceed by induction on the rank $m=\rk B$.
If $m=1$, then $\lambda(B)=0$, so $B$ cannot
be $\lambda$-defective.

Assume that the splitting lemma holds for all
nonempty dual-homogeneous configurations without
zero vectors of rank strictly less than $m$. By the induction hypothesis and the argument in Section~\ref{subsec:main-lemmas}, the min--max theorem
(Theorem~\ref{thm:min-max}) holds in all ranks below $m$.

Let $B$ be a $\lambda$-defective dual-homogeneous
configuration of rank $m$ without zero vectors.
We construct a dual-homogeneous partition of $B$
of cost $\lambda(B)$.

If $\lambda(B)=0$, every rank-one flat of $B$
has zero sum. Since $B$ contains no zero vectors,
these flats form a dual-homogeneous partition
of cost zero, which proves the lemma in this case.

We may therefore assume that $\lambda(B)>0$.
Let $F$ be the first nonempty flat of a longest non-splitting
flag in $B$ and put $D=B/F$.
By the flat quotient lemma (Lemma~\ref{lem:flat-quotient})
and the min--max theorem (Theorem~\ref{thm:min-max})
in rank $m-1$,
\[
\nu(D)=\lambda(D)=\lambda(B)-1<\rk D-1.
\]

Choose a minimal optimal partition
\[
D=D_1\disj\cdots\disj D_p.
\]
Put
\[
\beta_i=\rk D_i-1,\qquad
\beta=\sum_{i=1}^p\beta_i=\nu(D).
\]
Since $\nu(D)<\rk D-1$, we have $p\geq 2$.
By the rank inequalities for minimal optimal partitions
(Proposition~\ref{prop:minimal-optimal}), the spans of
distinct blocks intersect trivially. Hence
$\rk D_i<\rk D=m-1$ for every $i$.

By the induction hypothesis, every block $D_i$ is
$\lambda$-non-defective, since otherwise subdividing
it would decrease the total cost.

Let $C_i$ be the lifts of the blocks $D_i$ to
$B\setminus F$. Note that
$\rk C_i\leq\rk D_i+1<m$.
By the lemma on almost dual-homogeneous lifts
(Lemma~\ref{lem:block-sums}),
\[
\s(C_i)\in\{0,-\s(F)\},
\]
and $\lambda(C_i)=\beta_i$ whenever $\s(C_i)=0$.

Since $B$ is dual-homogeneous,
\[
\sum_{i=1}^p\s(C_i)=-\s(F).
\]
Since $\s(F)\ne 0$ and we work in characteristic zero,
exactly one lifted block has sum $-\s(F)$.
After renumbering, we have
\[
\s(C_1)=-\s(F),\qquad
\s(C_i)=0,\quad\lambda(C_i)=\beta_i
\qquad(i\geq 2).
\]

The configuration $F\disj C_1$ is dual-homogeneous
and has rank $\rk D_1+1=\beta_1+2$.
By the min--max theorem (Theorem~\ref{thm:min-max})
in lower ranks, $\nu(C_i)=\lambda(C_i)=\beta_i$
for every $i\geq 2$.

Taking $F\disj C_1$ as one block and optimally
partitioning each of the remaining blocks $C_i$,
we obtain a dual-homogeneous partition of $B$ of cost
\[
(\beta_1+1)+\sum_{i=2}^p\beta_i
=\beta+1=\lambda(B)<m-1.
\]
This completes the induction.
\end{proof}

\section{Subspace avoidance and reconstruction of the minimal optimal partition}
\label{sec:avoidance-reconstruction}

The construction in the proof of the flag existence
lemma (Lemma~\ref{lem:flag-existence}) also allows us
to control the span of the last flat of a longest
non-splitting flag. We use this to establish a subspace
avoidance criterion and to reconstruct the minimal
optimal partition.

Throughout this section, $B$ is a nonempty
dual-homogeneous vector configuration without zero
vectors. For a partition $B=B_1\disj\cdots\disj B_p$, we put
\[
\alpha_i=\rk B_i-1,\qquad
\alpha=\sum_{i=1}^p\alpha_i,
\]
and, for every nonempty $I\subseteq\{1,\ldots,p\}$,
\[
B_I=\bigsqcup_{i\in I}B_i,\qquad
\alpha_I=\sum_{i\in I}\alpha_i.
\]

\begin{lemma}[Subspace avoidance]
\label{lem:subspace-avoidance}
Let $B=B_1\disj\cdots\disj B_p$ be an optimal
dual-homogeneous partition, let $U\subseteq L(B)$
be a linear subspace, and let
$\pi_U\colon L(B)\to L(B)/U$ be the quotient map.
Then there exists a longest non-splitting flag in $B$
whose last flat spans a subspace meeting $U$ only in zero
if and only if
\begin{equation}\label{eq:subspace-avoidance}
\rk\pi_U(B_I)\geq\alpha_I,
\qquad\text{or equivalently}\qquad
\dim(U\cap L(B_I))\leq\rk B_I-\alpha_I,
\end{equation}
for every nonempty $I\subseteq\{1,\ldots,p\}$.
\end{lemma}

\begin{proof}
By the min--max theorem (Theorem~\ref{thm:min-max})
and the optimality criterion
(Theorem~\ref{thm:optimality}), we have $\lambda(B)=\alpha$,
and every $B_i$ is $\lambda$-non-defective.

To prove necessity, suppose that there exists a longest
non-splitting flag whose last flat spans a subspace
meeting $U$ only in zero.
As shown in the proof of Proposition~\ref{prop:lambda-le-nu},
we can assign exactly $\alpha_i$ vectors to each block
$B_i$ so that all $\alpha$ vectors are linearly independent
and belong to the span of the last flat.
For every $I$, the corresponding $\alpha_I$ vectors
span a subspace of $L(B_I)$ meeting $U$ only in zero.
This gives \eqref{eq:subspace-avoidance}.

For sufficiency, we apply Rado's theorem
(Theorem~\ref{thm:rado}) to the spaces $L(\pi_U(B_i))$.
By \eqref{eq:subspace-avoidance},
we can choose hyperplanes $H_i^0\subseteq L(B_i)$
such that the sum
\[
U+H_1^0+\cdots+H_p^0
\]
is direct.

We then apply Step~2 of the proof of the flag existence
lemma with $U$ added to the sum of the other hyperplanes
at each adjustment. Steps~3 and~4 apply without changes.
The span of the last flat of the resulting longest
non-splitting flag is $H_1+\cdots+H_p$ and meets $U$
only in zero.
\end{proof}

For a minimal optimal partition, the rank inequalities
for minimal optimal partitions
(Proposition~\ref{prop:minimal-optimal}) give
\[
\rk B_I\geq\alpha_I+2
\qquad\text{for }|I|\geq 2.
\]
Thus, if $\dim U=2$, condition \eqref{eq:subspace-avoidance}
holds automatically for $|I|\geq 2$, while for $I=\{i\}$
it is equivalent to $U\not\subseteq L(B_i)$.
Hence we obtain the following corollary.

\begin{corollary}[Plane avoidance]
\label{cor:plane-avoidance}
Let $B=B_1\disj\cdots\disj B_p$ be a minimal optimal
dual-homogeneous partition, and let $U\subseteq L(B)$
be a two-dimensional subspace.
Then there exists a longest non-splitting flag in $B$
whose last flat spans a subspace meeting $U$ only in zero
if and only if
\[
U\not\subseteq L(B_i)
\qquad\text{for every }i=1,\ldots,p.
\]
\end{corollary}

\begin{proposition}[Reconstruction of the minimal optimal partition]
\label{prop:reconstruction}
The minimal optimal dual-homogeneous partition of $B$
can be recovered from the spans of the last flats
of its longest non-splitting flags.
In particular, it is unique and can be obtained
from any optimal dual-homogeneous partition by
merging some of its blocks.
\end{proposition}

\begin{proof}
By the plane avoidance corollary
(Corollary~\ref{cor:plane-avoidance}), the two-dimensional
subspaces that meet the span of the last flat of every
longest non-splitting flag nontrivially are precisely
those contained in the spans of the blocks of a
minimal optimal partition.

Since the spans of distinct blocks intersect trivially
(Proposition~\ref{prop:minimal-optimal}), two vectors
of $B$ belong to the same block if and only if they
are collinear or the plane they span has the above
property. This recovers the partition, including its
rank-one blocks.

Since every optimal partition can be made minimal
optimal by successively merging its blocks, and the
minimal optimal partition is unique, the last
assertion follows.
\end{proof}

\end{document}